\documentclass{article}

\usepackage{fullpage}
\usepackage{amsmath,amsfonts,amssymb,amsthm,mathabx,enumitem,color,hyperref,cleveref,tikz,tcolorbox}

\newtheorem{theorem}{Theorem}[section]
\newtheorem{lemma}[theorem]{Lemma}
\newtheorem{corollary}[theorem]{Corollary}

\title{Irreducible subcube partitions: minimum and maximum size}
\author{\normalsize{Communicated by} \\ Yuval Filmus}
\date{December 2026}

\providecommand{\st}{{*}}
\DeclareMathOperator{\prt}{part}
\DeclareMathOperator{\dom}{dom}
\DeclareMathOperator{\rank}{rank}

\providecommand{\scp}{\mathcal{F}}

\begin{document}

\maketitle

\begin{abstract}
We show that the minimum size of a tight irreducible subcube partition is $2n-1$, and that the maximum size of an irreducible subcube partition of $\{0,1\}^n$ is $(2/3-o(1))2^n$.
\end{abstract}

\paragraph{AI statement} The results were obtained using ChatGPT~6--6.3. See \Cref{sec:AI} for more details.

\section{Introduction}

A \emph{subcube partition} is a partition of $\{0,1\}^n$ into subcubes (subsets formed by fixing some coordinates and allowing the others to vary freely). We call a singleton part a \emph{point}. A subcube partition is \emph{reducible} if we can find a proper subset of it, containing at least two parts, whose union is itself a subcube; otherwise it is \emph{irreducible}.

For example, the subcube partition $\st0,01,11$ is reducible since $01\cup11=\st1$ is a subcube (here $\st0$ represents the subcube consisting of all elements $x \in \{0,1\}^2$ such that $x_1$ is free and $x_2 = 0$). In contrast, here is an irreducible subcube partition of $\{0,1\}^3$:
\[
 000, 01\st, \st01, 1\st0, 111.
\]

Irreducible subcube partitions were studied thoroughly by Filmus et al.~\cite{filmus}. Their work left many questions open. In this work, we address two of them:

\smallskip

\begin{tcolorbox}[
  colback=gray!10,
  colframe=black,
  boxrule=1pt
]
\begin{itemize}
\item What is the minimum size of an irreducible subcube partition of $\{0,1\}^n$?

\item What is the maximum size of an irreducible subcube partition of $\{0,1\}^n$?    
\end{itemize}
\end{tcolorbox}

\subsection{Minimum size}

The minimum size of an irreducible subcube partition is always $1$, since the subcube partition with a single part consisting of all of $\{0,1\}^n$ is irreducible. In order to rule out such trivial examples, we consider subcube partitions in which all coordinates are ``relevant'': for every $i \in [n]$, there exists a pair of vertices, differing only in coordinate $i$, which belong to different parts. We call such subcube partitions \emph{tight}.

Filmus et al.\ conjectured that when $n \ge 3$, the minimum size of a tight irreducible subcube partition of $\{0,1\}^n$ is $2n-1$. We verify their conjecture.

\begin{theorem} \label{thm:minimum-size}
If $n \ge 3$ then the minimum size of a tight irreducible subcube partition of $\{0,1\}^n$ is $2n-1$.
\end{theorem}

\subsection{Maximum size}
We move on to discussing the maximum size of an irreducible subcube partition of $\{0,1\}^n$, which we denote by $M(n)$.

Filmus et al.\ showed that $M(n) \le \frac{2n-1}{3n-1} 2^n$ based on a result of Forcade~\cite{forcade}, and conjectured that the maximum size is $\frac{5}{8} 2^n$, based on numerical evidence for $n=5,6$ and a matching construction essentially due to Perezhogin~\cite{Perezhogin05}. However, it turns out that the upper bound is essentially tight:

\begin{theorem} \label{thm:maximum-size}
The maximum size of an irreducible subcube partition is
\[
 M(n) = \left(\frac{2}{3} - o(1)\right) 2^n.
\]
\end{theorem}

\paragraph{Terminology}

A subcube has \emph{fixed coordinates} and \emph{free coordinates}. For example, $\st01$ has the first coordinate free and the other two fixed.

A \emph{vertex} is an element of $\{0,1\}^n$. Subcubes in a subcube partition are called \emph{parts}. Parts of dimensions $0,1,2,3$ are called \emph{points, edges, squares, cubes}, respectively.

For a vertex $x \in \{0,1\}^n$, we denote by $x^{\oplus i}$ the vertex obtained by flipping the $i$'th coordinate.

\section{Minimum size}
\label{sec:minimum-size}

Let $n \ge 3$.
Filmus et al.~\cite{filmus} gave many examples of tight irreducible subcube partitions of $\{0,1\}^n$ of size $2n-1$, and conjectured that $2n-1$ is the minimal size. In this section, we prove their conjecture, thus proving \Cref{thm:minimum-size}.

The same methods enable a complete characterization of the extremal cases: if $\scp$ is a tight irreducible subcube partition of $\{0,1\}^{n+1}$ of size $2n+1$, then up to reordering and flipping coordinates, we can write $\scp = \st \scp_\st \cup 0 \scp_0 \cup 1 \scp_1$ such that $\scp_\st \cup \scp_0$ is a tight irreducible subcube partition of $\{0,1\}^n$ of size $2n-1$, and $|\scp_1| = 2$. (Here $c\scp_c = \{cP : P \in \scp_c\}$.) Since the proof is long-winded, we omit it here.

\paragraph{Proof sketch}
Let $\scp$ be a tight irreducible subcube partition of $\{0,1\}^n$, where $n \ge 3$.
An alternative way to describe $\scp$ is via the sets $A_1,\dots,A_n$, defined as follows: $A_i$ is the union of all parts of $\scp$ fixing $i$. Equivalently, $x \in A_i$ if $x,x^{\oplus i}$ belong to different parts.

Since $\scp$ is tight, $A_i$ is nonempty.
Since $A_i$ doesn't depend on $i$, it will sometimes be more natural to think of it as a subset of $\{0,1\}^{n-1}$.
We use $A_i$ to denote the version without coordinate $i$, and $\hat{A}_i$ to denote the version with coordinate $i$.

The proof is in two main steps:

\begin{enumerate}
\item We permute the coordinates so that for $2 \le i \le n-1$,
\[
 A_i \neq A_i|_{\{1,\dots,i-1\}} \times A_i|_{\{i+1,\dots,n\}}.
\]
We say that $[i-1]$ is not a factor of $A_i$.
\item For $i=0,\dots,n$, let $M_i$ be the $\scp \times \{0,1\}^i$ matrix in which row $P$ is the projection of $P$ to the first $i$ coordinates. Then
\begin{enumerate}[label=(\alph*)]
\item $\rank M_0 = 1$.
\item $\rank M_i \ge \rank M_{i-1} + 1$ since $\scp$ depends on $i$.
\item $\rank M_i \ge \rank M_{i-1} + 2$ for $2 \le i \le n-1$ since $[i-1]$ is not a factor of $A_i$.
\item $\rank M_n = |\scp|$.
\end{enumerate}
Thus $|\scp| \ge 1 + 1 + (n-2) \cdot 2 + 1 = 2n-1$.
\end{enumerate}

\subsection{Ordering the coordinates}
\label{sec:ordering}

\providecommand{\Cand}{\mathsf{Cand}}
\providecommand{\Inv}{\mathsf{Inv}}
\definecolor{orderaccent}{RGB}{0,117,79}

Our goal in this section is to prove the following lemma:

\begin{lemma} \label{lem:ordering}
Let $v_1,v_n \in [n]$ be distinct. We can order the remaining coordinates $v_2,\dots,v_{n-1}$ so that for every $2 \le i \le n-1$,
\[
 A_{v_i} \ne A_{v_i}|_{\{v_1,\dots,v_{i-1}\}} \times A_{v_i}|_{\{v_{i+1},\dots,v_n\}}.
\]
\end{lemma}

We say that $S$ is a \emph{factor} of $A$ if $A = A|_S \times A|_{\overline{S}}$. Thus \Cref{lem:ordering} asks for an order in which $\{v_1,\dots,v_{i-1}\}$ is not a factor of $A_{v_i}$ for any $2 \le i \le n-1$.

We construct the order $v_2,\dots,v_{n-1}$ in a myopic manner: in round $i$ we determine $v_i$ given only $v_1,\dots,v_{i-1}$ and $v_n$. Let $V_{<i} = \{v_1,\dots,v_{i-1}\}$ and let $V_{\ge i}$ be its complement. We need to choose $v_i$ among the set of \emph{candidates}:
\[
 \Cand(V_{<i}) = \{v \in V_{\ge i} \setminus \{v_n\} : V_{<i} \text{ is not a factor of } A_v\}.
\]

We should choose $v_i$ strategically in order to prevent future sets of candidates from being empty. This will be through a suitable invariant.
Consider any nonempty $U \subseteq V_{\ge i} \setminus \{v_n\}$. Let us imagine that we complete $V_{<i}$ to a full order satisfying \Cref{lem:ordering}: 

\begin{center}
\begin{tikzpicture}[x=1cm,y=1cm,
  ordinary/.style={circle,draw=black!75,fill=white,inner sep=0pt,
                   minimum size=5pt,line width=.65pt},
  member/.style={circle,fill=orderaccent,inner sep=0pt,minimum size=5pt}]
  \foreach \x/\lab in {0/1,2.3/{i-1},11.7/n}{
    \node[ordinary] at (\x,0) {};
    \node[below=6pt] at (\x,0) {$v_{\lab}$};
  }
  \foreach \x in {1.15,3.25,10.65}
    \node at (\x,0) {$\cdots$};
  \foreach \x in {5.4,6.6,7.2,8.4} \node[member] at (\x,0) {};
  \foreach \x in {4.8,6,7.8,9} \node[ordinary] at (\x,0) {};
  \foreach \x/\lab in {4.2/v_\alpha,9.6/v_\omega}{
    \draw[orderaccent,line width=.75pt,fill=white] (\x,0) circle[radius=5pt];
    \fill[orderaccent] (\x,0) circle[radius=3.15pt];
    \node[below=6pt] at (\x,0) {$\lab$};
  }
\end{tikzpicture}%
\end{center}
Here the elements of $U$ are colored green, and we highlighted its first and last elements.

Since $V_{>\omega}$ is not a factor of $A_{v_\omega}$, we can find $r > \omega$ such that $\{v_r\}$ is not a factor of $A_{v_\omega}$. Similarly, either $v_\alpha \in \Cand(V_{<i})$ or we can find $i-1 < \ell < \alpha$ such that $\{v_\ell\}$ is not a factor of $A_{v_\alpha}$. It turns out that the corresponding invariant suffices for proving \Cref{lem:ordering}.

Write $v_i \to v_j$ if $\{v_j\}$ is not a factor of $A_{v_i}$, or equivalently, $A_{v_i}$ depends on $v_j$ and $A_{v_i}|_{\{v_j\}} = \{0,1\}$. Write $U \to v_j$ if $v_i \to v_j$ for some $v_i \in U$. Finally, let $N(U)$ be the out-neighborhood of $U$:
\[
N(U) = \{v_j : U \to v_j\}.
\]
The invariant is:

\begin{tcolorbox}[
  colback=gray!10,
  colframe=black,
  boxrule=1pt
]
$\Inv(V_{<i})$ holds if for every nonempty $U \subseteq V_{\ge i} \setminus \{v_n\}$, either (i) $|N(U) \cap (V_{\ge i} \setminus U)| \ge 2$, or (ii) $|N(U) \cap (V_{\ge i} \setminus U)| = 1$ and $U \cap \Cand(V_{<i}) \ne \emptyset$.
\end{tcolorbox}

It might help to visualize the two options:

\begin{center}
\begin{tikzpicture}[x=1cm,y=1cm,
  ordinary/.style={circle,draw=black!75,fill=white,inner sep=0pt,
                   minimum size=5pt,line width=.65pt},
  member/.style={circle,fill=orderaccent,inner sep=0pt,minimum size=5pt}]
  \foreach \x/\lab in {0/1,2.3/{i-1},11.7/n}{
    \node[ordinary] at (\x,0) {};
    \node[below=6pt] at (\x,0) {$v_{\lab}$};
  }
  \node at (1.15,0) {$\cdots$};
  \foreach \x in {2.775,3.725,10.125,11.175}
    \node at (\x,0) {$\scriptstyle\cdots$};

  \node[ordinary] (vk) at (3.25,0) {};
  \node[below=6pt] at (3.25,0) {$v_k$};
  \node[ordinary] (vj) at (10.65,0) {};
  \node[below=6pt] at (10.65,0) {$v_j$};

  \foreach \x in {5.4,6.6,7.2,8.4} \node[member] at (\x,0) {};
  \foreach \x in {4.8,6,7.8,9} \node[ordinary] at (\x,0) {};

  \foreach \x/\lab/\name in {4.2/v_\alpha/va,9.6/v_\omega/vo}{
    \node[circle,draw=orderaccent,line width=.75pt,fill=white,
          inner sep=0pt,minimum size=10pt] (\name) at (\x,0) {};
    \fill[orderaccent] (\x,0) circle[radius=3.15pt];
    \node[below=6pt] at (\x,0) {$\lab$};
  }

  \draw[->,>=stealth,orderaccent,line width=.8pt]
    (va) to[out=110,in=70,looseness=1.6] (vk);
  \draw[->,>=stealth,orderaccent,line width=.8pt]
    (vo) to[out=70,in=110,looseness=1.6] (vj);
\end{tikzpicture}%
\end{center}

\begin{center}
\begin{tikzpicture}[x=1cm,y=1cm,
  ordinary/.style={circle,draw=black!75,fill=white,inner sep=0pt,
                   minimum size=5pt,line width=.65pt},
  member/.style={circle,fill=orderaccent,inner sep=0pt,minimum size=5pt}]

  \filldraw[fill=blue!8,draw=blue!40,rounded corners=4pt,
            line width=.6pt]
    (-.28,-.22) rectangle (2.58,.22);

  \foreach \x/\lab in {0/1,2.3/{i-1},11.7/n}{
    \node[ordinary] at (\x,0) {};
    \node[below=6pt] at (\x,0) {$v_{\lab}$};
  }
  \foreach \x in {1.15,3.25}
    \node at (\x,0) {$\cdots$};
  \foreach \x in {10.125,11.175}
    \node at (\x,0) {$\scriptstyle\cdots$};

  \node[ordinary] (vj) at (10.65,0) {};
  \node[below=6pt] at (10.65,0) {$v_j$};

  \foreach \x in {5.4,6.6,7.2,8.4} \node[member] at (\x,0) {};
  \foreach \x in {4.8,6,7.8,9} \node[ordinary] at (\x,0) {};

  \foreach \x/\lab/\name in {4.2/v_\alpha/va,9.6/v_\omega/vo}{
    \node[circle,draw=orderaccent,line width=.75pt,fill=white,
          inner sep=0pt,minimum size=10pt] (\name) at (\x,0) {};
    \fill[orderaccent] (\x,0) circle[radius=3.15pt];
    \node[below=6pt] at (\x,0) {$\lab$};
  }

  \draw[->,>=stealth,orderaccent,line width=.8pt]
    (va) to[out=135,in=65] (1.65,.22);
  \draw[->,>=stealth,orderaccent,line width=.8pt]
    (vo) to[out=70,in=110,looseness=1.6] (vj);
\end{tikzpicture}%
\end{center}

The invariant guarantees that the set of candidates is nonempty: choosing $U = V_{\ge i} \setminus \{v_n\}$, we have $V_{\ge i} \setminus U = \{v_n\}$, and so alternative~(ii) must hold.

The proof of \Cref{lem:ordering} breaks into two parts:

\begin{lemma} \label{lem:basis}
$\Inv(\{v_1\})$ holds.
\end{lemma}

\begin{lemma} \label{lem:step}
If $\Inv(V_{<i})$ holds and $2 \le i \le n-1$ then we can find $v \in \Cand(V_{<i})$ such that $\Inv(V_{< i} \cup \{v\})$ holds.
\end{lemma}

Together, these lemmas prove \Cref{lem:ordering}. Curiously, tightness and irreducibility are not invoked in the proof of \Cref{lem:step}.

\paragraph{A useful observation} We will use the following simple observation several times.

\begin{lemma} \label{lem:observation}
If $A$ is a union of parts of $\scp$ which is factored by $S$ and depends on $j \notin S$ then
\[
 A|_S \subseteq A_j|_S.
\]
\end{lemma}
\begin{proof}
Let $y \in A|_S$ and let $z \in A|_{\overline{S}}$ such that $z^{\oplus j} \notin A|_{\overline{S}}$. This means that $(y,z)$ belongs to one of the parts in $A$, while $(y,z^{\oplus j})$ doesn't. Therefore $(y,z) \in \hat{A}_j$.
\end{proof}

\subsubsection{The invariant holds initially} \label{sec:basis}

In this section we prove \Cref{lem:basis}. Since $\{v_1\}$ is a singleton, the two cases in the definition of the invariant collapse to a single case: given nonempty $U \subseteq V_{\ge 2} \setminus \{v_n\}$, we have to show that $|N(U) \setminus U| \ge 2$.

The proof is by contradiction. Let $U$ be an inclusion-minimal counterexample to the lemma, and let $J = N(U) \setminus U$. We will show that the assumption $|J| \le 1$ leads to a contradiction.

The assumption implies that if $v_i \notin U \cup J$ then $\{v_i\}$ factors $\hat{A}_u$ for all $u \in U$. Therefore $U \cup J$ factors $\hat{A}_u$ for all $u \in U$, and $A_u|_{\overline{U \cup J}}$ is a subcube.

We will reach a contradiction in three steps:
\begin{enumerate}
\item The subcubes $A_u|_{\overline{U \cup J}}$ coincide for $u \in U$. Call their common value $C$.
\item $C$ is the entire cube, and every part of $\scp$ fixes some coordinate of $U$.
\item Every part of $\scp$ keeps all coordinates in $\overline{U \cup J}$ free. Since $|U \cup J| \le n-1$, this contradicts tightness.
\end{enumerate}

\paragraph{First step}

We combine two observations:
\begin{itemize}
\item If $U' \subsetneq U$ is nonempty then $U' \to u$ for some $u \in U \setminus U'$.

Since $U$ is an inclusion-minimal counterexample to the lemma, we have $|N(U') \setminus U'| \ge 2$. Since $|N(U') \setminus U| \le |J| \le 1$, it follows that $|N(U') \cap (U \setminus U')| \ge 1$.

\item If $u' \to u''$ for some $u',u'' \in U$ then $A_{u'}|_{\overline{U \cup J}} \subseteq A_{u''}|_{\overline{U \cup J}}$.

This follows directly from \Cref{lem:observation}.
\end{itemize}

The first observation shows that the directed graph on $U$ corresponding to the relation $i \to j$ is strongly connected, and so all $A_u|_{\overline{U \cup J}}$ coincide by the second observation. Let $C$ be their common value, which is a subcube.

\paragraph{Second step}

Let $\Delta = \bigcup_{u \in U} \hat{A}_u$ be the union of all parts of $\scp$ which fix some coordinate in $U$. By definition, the remaining parts do not fix any coordinate in $U$, and so $\Delta$ is independent of $U$. The first step implies that $U \cup J$ factors $\Delta$, and so we can write
\[
 \Delta = \{0,1\}^U \times \Delta|_J \times C.
\]

Since $|J| \le 1$, the factor $\Delta|_J$ is necessarily a subcube. It follows that $\Delta$ is a subcube. Since $\scp$ is irreducible, either $\Delta \in \scp$ or $\Delta = \{0,1\}^n$. The former cannot happen, since $\Delta$ is composed of parts which fix a coordinate in $U$. Therefore $\Delta = \{0,1\}^n$, which implies that $C = \{0,1\}^{\overline{U \cup J}}$ and that every part of $\scp$ fixes some coordinate of $U$.

\paragraph{Third step}
Let $\prt(x)$ be the part of $\scp$ containing $x$. For an arbitrary $x \in \{0,1\}^n$, consider
\[
 D_x = \{ y : \prt(x)|_U = \prt(y)|_U \}.
\]

The second step shows that $A_u$ only depends on $U \cup J$ for $u \in U$. This implies that $\prt(x)|_U$ only depends on $x|_{U \cup J}$, and so
\[
 D_x = \prt(x)|_U \times D_x|_J \times \{0,1\}^{\overline{U \cup J}}.
\]

Once again, since $|J| \le 1$, the factor $D_x|_J$ is a subcube, and so $D_x$ itself is a subcube. Since $\scp$ is irreducible, either $D_x \in \scp$ or $D_x = \{0,1\}^n$. This time we can rule out the latter option, since $\prt(x)|_U \ne \st^U$ by the second step. Therefore $D_x \in \scp$, and so $\prt(x)$ keeps all coordinates in $\overline{U \cup J}$ free.

Since $x$ was arbitrary, it follows that no part of $\scp$ fixes any coordinate in $\overline{U \cup J}$, contradicting tightness.

\subsubsection{Maintaining the invariant} \label{sec:step}

In this section we complete the proof of \Cref{lem:ordering} by proving \Cref{lem:step}. For $2 \le i \le n-1$ and given $v_1,\dots,v_{i-1}$ such that $\Inv(V_{<i})$ holds, our goal is to find $v \in V_{\ge i}$ such that $\Inv(V_{< i} \cup \{v\})$ holds.
We find $v$ by constructing a ``possible completion'' of the ordering, and using it to rule out any inclusion-minimal \emph{obstruction}, that is, any set which invalidates $\Inv(V_{<i} \cup \{v\})$.

Construct a sequence $\sigma$ which starts at $v_n$ and goes backwards by repeatedly performing the following step until all coordinates of $V_{\ge i}$ are placed in $\sigma$:
\begin{itemize}
\item If any $u \in V_{\ge i} \setminus (\Cand(V_{<i}) \cup \sigma)$ has an out-neighbor in $\sigma$, add $u$ to $\sigma$.
\item Otherwise, among all $u \in \Cand(V_{<i}) \setminus \sigma$ which have an out-neighbor in $\sigma$, add one for which $A_u|_\sigma$ is inclusion-maximal.
\end{itemize}
Applying $\Inv(V_{<i})$ to $U = V_{\ge i} \setminus \sigma$, we see that the process can indeed continue until $\sigma$ contains all coordinates in $V_{\ge i}$.

\begin{tcolorbox}[
  colback=gray!10,
  colframe=black,
  boxrule=1pt
]
We choose $v$ as the leftmost coordinate in $\Cand(V_{<i})$ (the last element of $\Cand(V_{<i})$ added to $\sigma$).    
\end{tcolorbox}

In order to show that $\Inv(V_{<i} \cup \{v\})$ holds, we will rule out every possible obstruction. Let $U \subseteq V_{\ge i} \setminus \{v,v_n\}$ be an inclusion-minimal obstruction. We will show that:

\begin{enumerate}
\item $U$ must intersect $\Cand(V_{<i})$.

Among the points of intersection, we focus on the leftmost one $w$. Let $S$ consist of all coordinates to the right of $w$, let $u$ be the rightmost coordinate of $U$, and let $t$ be an out-neighbor of $u$ to the right of $u$, which exists by construction.

\begin{center}
\begin{tikzpicture}[x=1cm,y=1cm,
  ordinary/.style={circle,draw=black!75,fill=white,inner sep=0pt,
                   minimum size=5pt,line width=.65pt},
  member/.style={circle,fill=orderaccent,inner sep=0pt,minimum size=5pt}]

  \filldraw[fill=blue!6,draw=blue!45,rounded corners=4pt,line width=.6pt]
    (7.2,-.22) rectangle (11.98,.22);
  \node[blue!75!black,above=2pt] at (8.55,.22) {$S$};

  \foreach \x/\lab in {0/1,2.3/{i-1},11.7/n}{
    \node[ordinary] at (\x,0) {};
    \node[below=6pt] at (\x,0) {$v_{\lab}$};
  }
  \node at (1.15,0) {$\cdots$};
  \foreach \x in {2.92,4.18,10.125,11.175}
    \node at (\x,0) {$\scriptstyle\cdots$};

  \node[ordinary] at (3.55,0) {};
  \node[below=6pt,orange!70!red!75!black] at (3.55,0) {$v$};

  \foreach \x in {6.35,7.45,8.5} \node[member] at (\x,0) {};
  \foreach \x in {4.8,5.85,7.98,9.05} \node[ordinary] at (\x,0) {};

  \draw[orderaccent,line width=.75pt,fill=white]
    (5.35,0) circle[radius=5pt];
  \fill[orderaccent] (5.35,0) circle[radius=3.15pt];

  \node[member] at (6.9,0) {};
  \node[below=6pt,orange!70!red!75!black] at (6.9,0) {$w$};

  \node[circle,draw=orderaccent,line width=.75pt,fill=white,
        inner sep=0pt,minimum size=10pt] (vu) at (9.6,0) {};
  \fill[orderaccent] (vu.center) circle[radius=3.15pt];
  \node[below=6pt] at (9.6,0) {$u$};

  \node[ordinary] (vt) at (10.65,0) {};
  \node[below=6pt] at (10.65,0) {$t$};

  \draw[->,>=stealth,orderaccent,line width=.8pt]
    (vu) to[out=70,in=110,looseness=1.6] (vt);
\end{tikzpicture}%
\end{center}

\item $w$ is the leftmost coordinate in $U$.

This is a consequence of the preference given in the construction of $\sigma$ to coordinates not in $\Cand(V_{<i})$.

\begin{center}
\begin{tikzpicture}[x=1cm,y=1cm,
  ordinary/.style={circle,draw=black!75,fill=white,inner sep=0pt,
                   minimum size=5pt,line width=.65pt},
  member/.style={circle,fill=orderaccent,inner sep=0pt,minimum size=5pt}]

  \filldraw[fill=blue!6,draw=blue!45,rounded corners=4pt,line width=.6pt]
    (5.6,-.22) rectangle (11.98,.22);
  \node[blue!75!black,above=2pt] at (8.55,.22) {$S$};

  \foreach \x/\lab in {0/1,2.3/{i-1},11.7/n}{
    \node[ordinary] at (\x,0) {};
    \node[below=6pt] at (\x,0) {$v_{\lab}$};
  }
  \node at (1.15,0) {$\cdots$};
  \foreach \x in {2.92,4.18,10.125,11.175}
    \node at (\x,0) {$\scriptstyle\cdots$};

  \node[ordinary] at (3.55,0) {};
  \node[below=6pt,orange!70!red!75!black] at (3.55,0) {$v$};

  \foreach \x in {6.35,6.9,7.45,8.5} \node[member] at (\x,0) {};
  \foreach \x in {4.8,5.85,7.98,9.05} \node[ordinary] at (\x,0) {};

  \draw[orderaccent,line width=.75pt,fill=white]
    (5.35,0) circle[radius=5pt];
  \fill[orderaccent] (5.35,0) circle[radius=3.15pt];
  \node[below=6pt,orange!70!red!75!black] at (5.35,0) {$w$};

  \node[circle,draw=orderaccent,line width=.75pt,fill=white,
        inner sep=0pt,minimum size=10pt] (vu) at (9.6,0) {};
  \fill[orderaccent] (vu.center) circle[radius=3.15pt];
  \node[below=6pt] at (9.6,0) {$u$};

  \node[ordinary] (vt) at (10.65,0) {};
  \node[below=6pt] at (10.65,0) {$t$};

  \draw[->,>=stealth,orderaccent,line width=.8pt]
    (vu) to[out=70,in=110,looseness=1.6] (vt);
\end{tikzpicture}%
\end{center}

\item $A_w|_S \subsetneq A_v|_S$.

This contradicts the way we chose $w$. Recall that we chose $w$ so that $A_w|_S$ is inclusion-maximal among all elements of $\Cand(V_{<i})\setminus S$ with an out-neighbor in $S$. It turns out that $A_w|_S$ is inclusion-maximal among all elements of $\Cand(V_{<i})\setminus S$, which is why we reach a contradiction.
\end{enumerate}

\paragraph{First step}

We would like to show that $U$ intersects $\Cand(V_{<i})$. Indeed, otherwise $|N(U) \cap (V_{\ge i} \setminus U)| \ge 2$, and so the only way in which $U$ can invalidate $\Inv(V_{<i} \cup \{v\})$ is if $U \to v$, say $u \to v$, and $U \cap \Cand(V_{<i} \cup \{v\}) = \emptyset$. Since $u \notin \Cand(V_{<i}),\Cand(V_{<i} \cup \{v\})$, both $V_{<i}$ and $V_{<i} \cup \{v\}$ factor $A_u$, and so $\{v\}$ factors $A_u$. However, this contradicts $u \to v$.

We define $w,S,u,t$ as in the sketch above. Since $U$ is an obstruction and $u \to t$, we see that $U \cap \Cand(V_{<i} \cup \{v\}) = \emptyset$ and $N(U) \cap (V_{\ge i} \setminus (U \cup \{v\})) = \{t\}$.

\paragraph{Second step}

We would like to show that $w$ is in fact the leftmost coordinate in $U$, or equivalently, that $U' = U \setminus (S \cup \{w\})$ is empty.

\begin{center}
\begin{tikzpicture}[x=1cm,y=1cm,
  ordinary/.style={circle,draw=black!75,fill=white,inner sep=0pt,
                   minimum size=5pt,line width=.65pt},
  member/.style={circle,fill=orderaccent,inner sep=0pt,minimum size=5pt}]

  \foreach \x in {5.35,6.35}
    \filldraw[fill=orderaccent!12,draw=orderaccent!75,
              rounded corners=4pt,line width=.6pt]
      (\x-.245,-.22) rectangle (\x+.245,.22);
  \draw[orderaccent!75,line width=.6pt]
    (5.35,.22) -- (5.35,.32) -- (6.35,.32) -- (6.35,.22);
  \node[orderaccent!85!black,above=2pt] at (5.85,.22) {$U'$};

  \filldraw[fill=blue!6,draw=blue!45,rounded corners=4pt,line width=.6pt]
    (7.2,-.22) rectangle (11.98,.22);
  \node[blue!75!black,above=2pt] at (8.55,.22) {$S$};

  \foreach \x/\lab in {0/1,2.3/{i-1},11.7/n}{
    \node[ordinary] at (\x,0) {};
    \node[below=6pt] at (\x,0) {$v_{\lab}$};
  }
  \node at (1.15,0) {$\cdots$};
  \foreach \x in {2.92,4.18,10.125,11.175}
    \node at (\x,0) {$\scriptstyle\cdots$};

  \node[ordinary] at (3.55,0) {};
  \node[below=6pt,orange!70!red!75!black] at (3.55,0) {$v$};

  \foreach \x in {6.35,7.45,8.5} \node[member] at (\x,0) {};
  \foreach \x in {4.8,5.85,7.98,9.05} \node[ordinary] at (\x,0) {};

  \draw[orderaccent,line width=.75pt,fill=white]
    (5.35,0) circle[radius=5pt];
  \fill[orderaccent] (5.35,0) circle[radius=3.15pt];

  \node[member] at (6.9,0) {};
  \node[below=6pt,orange!70!red!75!black] at (6.9,0) {$w$};

  \node[circle,draw=orderaccent,line width=.75pt,fill=white,
        inner sep=0pt,minimum size=10pt] (vu) at (9.6,0) {};
  \fill[orderaccent] (vu.center) circle[radius=3.15pt];
  \node[below=6pt] at (9.6,0) {$u$};

  \node[ordinary] (vt) at (10.65,0) {};
  \node[below=6pt] at (10.65,0) {$t$};

  \draw[->,>=stealth,orderaccent,line width=.8pt]
    (vu) to[out=70,in=110,looseness=1.6] (vt);
\end{tikzpicture}%
\end{center}

If $U'$ is nonempty then since $U$ is an inclusion-minimal obstruction, $U'$ cannot be an obstruction.
Recalling that $U \cap \Cand(V_{<i} \cup \{v\}) = \emptyset$, this implies that $|N(U') \cap (V_{\ge i} \setminus (U' \cup \{v\}))| \ge 2$. In particular, $U' \to r'$ for some $r' \in V_{\ge i} \setminus (U' \cup \{v\})$ different from $w$, say $u' \to r'$.
We would like to show that $r' \in S$ and so $u'$ could have been added to $\sigma$ instead of $w$, which contradicts the definition of $\sigma$.

Recall that $N(U) \cap (V_{\ge i} \setminus (U \cup \{v\})) = \{t\}$. Hence if $r' \notin U$ then $r' = t \in S$. Otherwise, $r' \in U \setminus U' \subseteq S \cup \{w\}$, and so $r' \in S$ since $r' \ne w$.

\paragraph{Third step} In this step we show that $A_w|_S \subsetneq A_v|_S$, and reach a contradiction.

\smallskip
\emph{First part.} Let us first show that $A_w|_S \subsetneq A_v|_S$ indeed results in contradiction.
We do so by finding $c \in \Cand(V_{<i}) \setminus S$ which has an out-neighbor in $S$ and satisfies $A_c|_S \supseteq A_v|_S \supsetneq A_w|_S$. This contradicts the inclusion-maximality of $A_w|_S$ among all such coordinates.

The construction of $\sigma$ shows that there is a directed path from $v$ to $v_n$ using only rightward edges: $v = r_0 \to r_1 \to \cdots \to r_m = v_n$.
Let $r_\ell$ be the first point which has an out-neighbor in $S$; clearly $r_\ell \notin S$. We will take $c = r_\ell$.

For each $j < \ell$, the coordinate $r_j$ has no out-neighbor in $S$, and so $S$ factors $A_{r_j}$. Applying \Cref{lem:observation} to $A = \hat{A}_{r_j}$, which is the union of all parts fixing $r_j$, we see that $A_{r_j}|_S \subseteq A_{r_{j+1}}|_S$. Thus $A_v|_S \subseteq A_c|_S$. To complete the proof, we observe that $c \in \Cand(V_{<i})$, since when adding $w$ to $\sigma$,  the only coordinates in $V_{\ge i} \setminus S$ with an out-neighbor in $\sigma$ belonged to $\Cand(V_{<i})$.

\smallskip
\emph{Second part.} It remains to show that $A_w|_S \subsetneq A_v|_S$. The proof goes via the set $\Delta = \bigcup_{p \in U} \hat{A}_p$, also considered in the proof of \Cref{lem:basis}. Since $w \in U$, it suffices to show that $A_w|_S \subsetneq \Delta|_S \subseteq A_v|_S$.

Recall that $U \cap \Cand(V_{<i} \cup \{v\}) = \emptyset$ and $N(U) \cap (V_{\ge i} \setminus (U \cup \{v\})) = \{t\}$. In other words, for all $p \in U$, the set $A_p$ is factored by $V_{<i} \cup \{v\}$ as well as by $\{q\}$ for all $q \in V_{\ge i} \setminus (U \cup \{v,t\})$. Thus for all $p \in U$,
\[
 \hat{A}_p = A_p|_{V_{<i} \cup \{v\}} \times \hat{A}_p|_{U \cup \{t\}} \times A_p|_{V_{\ge i} \setminus (U \cup \{v,t\})},
\]
where the third factor is a subcube.

Arguing as in the first step of the proof of \Cref{lem:basis}, we see that the first factors and the third factors coincide for all $p \in U$ (we cannot use the same argument for the second factor, since its scope includes $U$). Denoting them by $B,D$, we can write
\[
 \hat{A}_p = B \times \hat{A}_p|_{U \cup \{t\}} \times D,
\]
where $D$ is a subcube.

As in the second step of the proof of \Cref{lem:basis}, $\Delta$ is independent of $U$, and so the factorizations of the sets $\hat{A}_p$ comprising it imply that
\[
 \Delta = B \times \{0,1\}^U \times \Delta|_{\{t\}} \times D.
\]
Thus $\Delta|_{\overline{V_{<i} \cup \{v\}}}$ is a subcube. In particular, $S \subseteq \overline{V_{<i} \cup \{v\}}$ factors $\Delta$, and $\Delta|_S$ is a subcube.

We claim that $\Delta$ depends on $v$, and so $\Delta|_S \subseteq A_v|_S$ by \Cref{lem:observation}.
Equivalently, we need to show that $B$ depends on $v$. If this is not the case then the factorization of $\hat{A}_p$ shows that $V_{<i}$ is a factor of $A_p$ for all $p \in U$, and so $U$ is disjoint from $\Cand(V_{<i})$, which we ruled out in the first step.

We complete the proof by showing that $A_w|_S \neq \Delta|_S$.
We first notice that $S$ factors $A_w$. Indeed, the second step shows that $U \setminus \{w\} \subseteq S$. Since $D$ is a subcube, this shows that $\hat{A}_w$ is factored by any set containing $U \cup \{t\}$ and contained in $\overline{V_{<i} \cup \{v\}}$. This is almost the case for $S$, except that $w \notin S$. Since $\hat{A}_w$ is independent of $w$, indeed $S$ factors $\hat{A}_w$ and so $A_w$.

Thus $A_w = A_w|_S \times A_w|_{\overline{S}}$.
If $A_w|_S$ equaled $\Delta|_S$ then since $\Delta|_S$ is a subcube, it would follow that $\{s\}$ factors $A_w$ for every $s \in S$, and in particular, $w$ has no out-neighbor in $S$, which is impossible since $w$ was added to $\sigma$ when $\sigma$ was $S$. Thus $A_w|_S \ne \Delta|_S$, completing the proof.

\subsection{The lower bound}
\label{sec:lower-bound-proof}

In this section we complete the proof of \Cref{thm:minimum-size}. Permute the coordinates so that the property in \Cref{lem:ordering} holds for $v_i = i$. We prove \Cref{thm:minimum-size} by considering the matrices $M_0,\dots,M_n$, defined as follows: $M_i$ is the $\mathcal{F} \times \{0,1\}^i$ matrix with
\[
 M_i(P,y) = \mathbf{1}\{y \in P|_{[i]}\} = \mathbf{1}\{\text{some $x \in P$ satisfies $x|_{[i]} = y$}\}.
\]

The following properties are easy to show:
\begin{enumerate}[label=(\alph*)]
\item $M_0$ is an all-$1$ column, and so $\rank M_0 = 1$.
\item $M_n$ consists of $|\scp|$ rows with disjoint supports, and so $\rank M_n = |\scp|$.
\end{enumerate}

We would like to compare $\rank(M_i)$ and $\rank(M_{i-1})$ for $1 \le i \le n$.

\begin{lemma} \label{lem:rank-increase}
We have
\begin{itemize}
\item If $1 \le i \le n$ then $\rank(M_i) \ge \rank(M_{i-1}) + 1$.
\item If $2 \le i \le n-1$ then $\rank(M_i) \ge \rank(M_{i-1}) + 2$.
\end{itemize}
\end{lemma}
\begin{proof}
Consider the map $T$ which takes a row $v$ indexed by $\{0,1\}^i$ to the row $Tv$ indexed by $\{0,1\}^{i-1}$ formed by summing over the last coordinate: $Tv(y) = v(y0) + v(y1)$. This maps the $P$'th row of $M_i$ to either double the $P$'th row of $M_{i-1}$ (if $i$ is free in $P$) or to the $P$'th row of $M_{i-1}$ (otherwise). Thus
\[
 \rank(M_i) = \rank(M_{i-1}) + \dim\ker T,
\]
where we think of $T$ as a map from the row span of $M_i$ to the row span of $M_{i-1}$.

The kernel of $T$ consists of rows $v$ in the row span of $M_i$ such that $v(y0) = -v(y1)$. We can construct such a row for each $z \in \{0,1\}^{n-i}$ as follows:
\[
 v_z(yb) = \sum_{\substack{P_i = 0 \\ z \in P|_{\{i+1,\dots,n\}}}} M_i(P,yb) - \sum_{\substack{P_i = 1 \\ z \in P|_{\{i+1,\dots,n\}}}} M_i(P,yb) = (-1)^b \mathbf{1}\{yz \in A_i\}.
\]

Recall that $A_i$ is nonempty since $\scp$ is tight. Taking any $z \in A_i|_{\{i+1,\dots,n\}}$ gives a nonzero $v_z$, and so $\dim \ker T \ge 1$.

Now suppose $2 \le i \le n-1$. If $\dim \ker T = 1$ then all nonzero $v_z$ must be equal, say to $v$. Since $v_z(y0) = \mathbf{1}\{yz \in A_i\}$, this shows that
$A_i = \{ y : v(y0) = 1 \} \times \{ z : v_z = v \}$,
contradicting \Cref{lem:ordering}.
\end{proof}

\Cref{thm:minimum-size} (lower bound) immediately follows.

\section{Maximum size}
\label{sec:maximum-size}

Recall that $M(n)$ is the maximum size of an irreducible subcube partition of $\{0,1\}^n$. In this section we prove \Cref{thm:maximum-size}, which states that
\[
 M(n) = \left(\frac23 - o(1)\right) 2^n.
\]

\subsection{The upper bound}
\label{sec:upper-bound}

We start by recalling the upper bound due essentially to Forcade~\cite{forcade}, which already appears in~\cite{filmus}. This will serve as motivation for our construction.

\begin{lemma} \label{lem:forcade}
The maximum size of an irreducible subcube partition satisfies
\[
 M(n) \le \frac{2n-1}{3n-1} 2^n = \left(1 - \Theta\left(\frac1n\right)\right) \frac{2}{3} \cdot 2^n.
\]
\end{lemma}
\begin{proof}
Consider any irreducible subcube partition of $\{0,1\}^n$. Partition any subcube of dimension larger than $1$ into edges in an arbitrary way, resulting in a subcube partition with $v$ points and $e = (2^n-v)/2$ edges. We will upper-bound $v + e$.

Consider the bipartite graph between the points and the edges of the partition, in which a point $x$ is adjacent to an edge $\{y,z\}$ if $x$ is adjacent to either $y$ or $z$ in $\{0,1\}^n$ (i.e., $x$ differs from $y$ or $z$ in a single coordinate).

If we flip any coordinate of a point then we must reach an edge, since otherwise the original subcube partition would have been reducible. Therefore each point has degree $n$.

Conversely, every edge $\{y,z\}$ has degree at most $n-1$. Indeed, if the edge has direction $i$ (i.e., $y,z$ differ in coordinate $i$), then $\{y,z\}$ has no neighbors in direction $i$. For each direction $j \neq i$, at most one of the $j$-neighbors of $y,z$ can be a point, since otherwise the original subcube partition would have been reducible.

We conclude that $nv \leq (n-1)e = (n-1)(2^n-v)/2$, and so $v \le \frac{n-1}{3n-1} 2^n$. Consequently, $v+e=(2^n+v)/2 \le \frac{2n-1}{3n-1} 2^n$.
\end{proof}

\subsection{The lower bound in a nutshell} \label{sec:lower-bound}

The proof of \Cref{lem:forcade} shows that an irreducible subcube partition of size close to $\frac{2}{3} 2^n$ should have roughly $\frac{1}{3} 2^n$ points and roughly $\frac{1}{3} 2^n$ edges. This suggests the following construction:
\begin{itemize}
    \item Start with an initial subcube partition formed by ``reserving'' all vertices at levels $0,3,6,\dots$ (the level of a vertex being its Hamming weight), choosing maximum matchings between vertices at levels $1,2;4,5;7,8,\dots$, with the ``leftovers'' left as points.
    \item Make this partition irreducible by merging reducible subsets in some arbitrary way.
\end{itemize}
Roughly $1/3$ of the vertices of $\{0,1\}^n$ lie at levels $0,3,6,\dots$.
An elementary calculation shows that a maximum matching leaves only an $O(1/\sqrt{n})$ fraction of the vertices unmatched, and so the question is how many parts are lost in the second step.

The first thing to try is to take a uniformly random maximum matching between each pair of levels. However, this creates too many subsets whose union is a cube (a three-dimensional subcube). To see this, we count the expected number of such cubes of the form $000,01\st,\st01,1\st0,111$.

Any such cube straddles levels $\ell,\ldots,\ell+3$ for some $\ell$, and consists of two points at levels $\ell,\ell+3$, and three edges, each straddling levels $\ell+1,\ell+2$. This can only happen if $\ell\equiv 0 \pmod{3}$. There are roughly $\frac{1}{3} 2^n$ possible choices for the bottom vertex, and $2 \cdot \binom{n}{3}$ choices to complete the cube (the factor of $2$ corresponds to a choice between $01\st,\st01,1\st0$ and $10\st,\st10,0\st1$).

A typical $\ell$ satisfies $\ell \approx n/2$. Considering the degrees in the corresponding bipartite graph, we see that the probability that each edge is chosen is roughly $2/n$. It turns out that these events are approximately independent, and so the expected number of such cubes in the initial subcube partition is roughly
\[
 \frac{1}{3} 2^n \cdot 2 \cdot \binom{n}{3} \cdot \left(\frac{2}{n}\right)^3 \approx \frac{8}{9} 2^n.
\]
A second moment argument (which we skip) shows that with high probability, the initial subcube partition contains $\Omega(2^n)$ such cubes, and so the merging step loses $\Omega(2^n)$ many parts.

We get around this issue by selecting an appropriate subset of allowed edges in the first step. Our choice guarantees that the number of cubes (and higher-dimensional subcubes) is small, while maintaining the property that the initial subcube partition contains $(2/3 - o(1)) 2^n$ parts.

\subsection{The construction}
\label{sec:construction}

Let $p>3$ be a large prime which is $o(n)$ (we will set parameters later on). We assign to each coordinate $1,\dots,n$ a nonzero hash value $h(i) \in \mathbb{Z}_p$ in an even way (so each value appears $\lfloor \frac{n}{p-1} \rfloor$ or $\lceil \frac{n}{p-1} \rceil$ many times), and define the hash of a vertex $x$ to be
\[
 h(x) = \sum_{i=1}^n x_i h(i).
\]

For $r \ge 0$ such that $3r+2 \le n$, consider the bipartite graph $G_r$ between vertices $x \in \{0,1\}^n$ at level $3r+1$ and vertices $y \in \{0,1\}^n$ at level $3r+2$ in which $(x,y)$ is an edge if $(x,y)$ are adjacent and $h(y) = 2h(x)$; equivalently, the edge $(x,y)$ is in a direction $i$ satisfying $h(i) = h(x)$.

We construct a random irreducible subcube partition in two steps:
\begin{itemize}
\item Choose uniformly random maximum matchings of $G_r$ for every $r$.

The initial subcube partition $C_1$ consists of:
\begin{enumerate}[label=(\alph*)]
\item All points at levels $3r$, and at level $n$ if $n \equiv 1 \pmod 3$.
\item All edges in the chosen matchings of the $G_r$.
\item A point for each vertex left unmatched in the $G_r$.
\end{enumerate}
\item Make $C_1$ into an irreducible subcube partition $C_2$ by iteratively reducing subsets whose union is a subcube, in an arbitrary way.
\end{itemize}

We will show that for an appropriate choice of $p$, the expected number of parts in $C_2$ is $(2/3 - o(1)) 2^n$.

\begin{theorem} \label{thm:one-label}
There is a choice of $p$ for which the expected number of parts in $C_2$ is at least $(2/3 - o(1)) 2^n$.
\end{theorem}

Before explaining the general idea of the proof, let us see how the construction handles the issue of cubes of the form considered above. Consider any cube in $C_2$ whose bottom vertex is $x$. Suppose that the free coordinates of the cube are $i,j,k$, and that its edges are
\[ \{x+e_i,x+e_i+e_j\}, \{x+e_j,x+e_j+e_k\}, \{x+e_k,x+e_k+e_i\}, \]
where $e_i$ is the $i$'th unit vector. By definition of $G_r$, we have $h(x+e_i+e_j)=2h(x+e_i)$ (working over $\mathbb{Z}_p$), and so $h(x)=h(e_j)-h(e_i)$. Similarly, $h(x)=h(e_k)-h(e_j)$ and $h(x)=h(e_i)-h(e_k)$. Summing all of these equations, we obtain $3h(x)=0$ and so $h(x)=0$. It turns out that the distribution of $h(\mathbf{x})$ for a random $\mathbf{x}$ is roughly uniform, and so $C_2$ contains at most $O(2^n/p)$ cubes of this form. For $p = \omega(1)$, this is $o(2^n)$.

\medskip

We can now explain the main steps of the proof:
\begin{itemize}
\item We start by showing that $C_1$ has $\bigl(2/3 - O(\sqrt{p/n} + 1/p)\bigr) 2^n$ parts.

We decompose each graph $G_r$ into its connected components. Each connected component is bi-regular, and so every maximum matching saturates the smaller side. This allows us to show that the number of vertices in the $G_r$ which are unmatched in $C_1$ is $O(\sqrt{p/n} + 1/p) 2^n$ --- we call these \emph{unmatched vertices} --- and so to bound the size of $C_1$.

\item We show that if $\Lambda$ is a subcube whose free coordinates have many different hash values (more than $cp$ for an appropriate $c \in (0,1)$) then it is very likely that $C_1$ will contain an edge that has one endpoint inside $\Lambda$ and another endpoint outside $\Lambda$ (we say that $\Lambda$ is \emph{crossed}), and in particular, $\Lambda$ doesn't get merged when forming $C_2$. This event is so likely that taking a union bound over all potential $\Lambda$, the probability that any of them is merged is $o(1)$.

In order to show that $\Lambda$ is crossed with high probability, we show that there are many potential crossing edges which belong to different connected components of the graphs $G_r$.

\item In contrast, if the free coordinates of $\Lambda$ have fewer than $cp$ different hash values, we show that a constant fraction of vertices contained in $\Lambda$ must be unmatched vertices, \emph{except possibly if $\dim \Lambda = 3$}. This allows us to relate the number of parts lost when forming $C_2$ to the number of unmatched vertices, which we bounded in the first step.

\item Finally, as shown above, at most $O(1/p) 2^n$ cubes without unmatched vertices are merged when forming $C_2$. Altogether, we conclude that in expectation, $|C_1| - |C_2| = O(\sqrt{p/n} + 1/p) 2^n$, and so $|C_2| = \bigl(2/3 - O(\sqrt{p/n} + 1/p)\bigr) 2^n$.
\end{itemize}

Choosing $p \approx n^{1/3}$, we deduce that in expectation, $C_2$ has $(2/3 - O(1/n^{1/3})) 2^n$ parts.

\medskip

There is a gap between the upper bound of \Cref{lem:forcade}, which gives an upper bound of $(2/3 - \Omega(1/n)) 2^n$, and the lower bound of $(2/3 - O(1/n^{1/3})) 2^n$ which we obtain in this section. We can close part of it by enlarging the graphs $G_r$: instead of allowing $(x,x+e_i)$ to be an edge only when $h(i) = h(x)$, we also allow $h(i) = h(x) + 1$. This results in an irreducible subcube partition whose expected number of parts is $(2/3 - O(1/\sqrt{n})) 2^n$. Since the analysis is a lot more challenging, we skip it here.

It is also possible to show that $O(1/\sqrt{n}))$ is the limit for all constructions of this type. In more detail, given a subcube partition $C_1$ consisting of points and edges in which all vertices whose Hamming weight is divisible by~$3$ are points, there is an irreducible subcube partition $C_2$ which results from merging parts of $C_1$ whose size is $(2/3 - \Omega(1/\sqrt{n})) 2^n$. The proof is quite simple, but nevertheless we skip it here.

\subsection{Two technical lemmas}

The rest of this section contains the formal analysis of the construction. The analysis requires two technical results about the joint distribution of $h(\mathbf{x})$ and $w_3(\mathbf{x}) = |\mathbf{x}| \bmod 3$, which is the Hamming weight modulo $3$, where $\mathbf{x}$ is a random vertex inside a subcube.

The first lemma states that for subcubes whose free coordinates have $\Omega(p)$ different hash values, the joint distribution of $(w_3(\mathbf{x}),h(\mathbf{x}))$ is approximately uniform, where $\mathbf{x}$ is a random vertex in the subcube.
(This is not true without any assumption --- consider for example the extreme case in which all hash values are the same.)

\begin{lemma}[Equidistribution] \label{lem:equidistribution}
Suppose that $\Lambda$ is a subcube whose free coordinates have at least $cp$ different hash values, for some $c \in (0,1)$. Then
\[
 \Pr_{\mathbf{x} \in \Lambda}[h(\mathbf{x}) = v \text{ and } w_3(\mathbf{x}) = w] = \frac{1}{3p} \pm e^{-\Omega(p)} \text{ for all } v,w,
\]
where $\mathbf{x}$ is distributed uniformly over $\Lambda$ and the hidden constant depends on $c$. 
\end{lemma}

We will also need the following more standard variant, which follows easily from Markov chain theory.

\begin{lemma} \label{lem:equidistribution-w3}
For any subcube $\Lambda$,
\[
 \Pr_{\mathbf{x} \in \Lambda}[w_3(\mathbf{x}) = w] = \frac{1}{3} \pm e^{-\Omega(\dim \Lambda)} \text{ for all } w,
\]
where $\mathbf{x}$ is distributed uniformly over $\Lambda$.
\end{lemma}
\begin{proof}[Proof idea]
The Markov chain corresponding to $w_3(\mathbf{x})$, which is the same for all $\Lambda$, is ergodic and its stationary distribution is uniform.
\end{proof}

The second lemma will help us address the opposite situation.

\begin{lemma}[Anticoncentration] \label{lem:anticoncentration}
Suppose that $\Lambda$ is a subcube whose free coordinates have $r$ many different hash values, where $r \ge R$ for some absolute constant $R > 0$. Then
\[
 \Pr_{\mathbf{x} \in \Lambda}[h(\mathbf{x}) = v \text{ and } w_3(\mathbf{x}) = w] \le \frac{1}{3p} + O(r^{-3/2}) \text{ for all } v,w,
\]
where $\mathbf{x}$ is distributed uniformly over $\Lambda$.

Similarly, if $\dim \Lambda \ge R$ then
\[
 \Pr_{\mathbf{x} \in \Lambda}[h(\mathbf{x}) = v \text{ and } w_3(\mathbf{x}) = w] \le \frac{1}{3p} + O((\dim \Lambda)^{-1/2}) \text{ for all } v,w,
\]
\end{lemma}

\medskip

The proof of \Cref{lem:equidistribution} is a straightforward Fourier argument, while \Cref{lem:anticoncentration} follows from a Hal\'asz inequality of Chen~\cite{chen2026reciprocal}. Readers who find these lemmas believable are invited to skip the technical proofs.

\begin{proof}[Proof of \Cref{lem:equidistribution}]
We can assume that $p$ is large enough as a factor of $c$, since otherwise the statement trivializes.

We can break $h(\mathbf{x})$ and $w_3(\mathbf{x})$ into two parts: a fixed part stemming from the fixed coordinates of $\Lambda$, and a varying part stemming from the free coordinates of $\Lambda$. It suffices to prove the statement for the varying part.

Let $\mu\colon \mathbb{Z}_p \times \mathbb{Z}_3 \to \mathbb{R}$ be the distribution of $(h,w_3)$ over the varying part. We can write $\mu$ as a convolution of $\dim \Lambda$ distributions $\mu_i$, one for each free coordinate of $\Lambda$. The distribution $\mu_i$ has Fourier expansion
\[
 \hat\mu_i(V,W) = \frac{1+\exp(2\pi \mathbf{i} (Vh(i)/p+W/3))}{2},
\]
and so, denoting the set of free coordinates by $F$,
\[
 \hat\mu(V,W) = \prod_{i \in F} \frac{1+\exp(2\pi \mathbf{i} (Vh(i)/p+W/3))}{2}.
\]
Fourier inversion together with $\hat\mu(0,0) = 1$ shows that for every $v,w$,
\[
 \left|\mu(v,w) - \frac{1}{3p}\right| \le \frac{1}{3p} \sum_{(V,W) \neq (0,0)} |\hat{\mu}(V,W)| = \frac{1}{3p} \sum_{(V,W) \ne (0,0)} \prod_{i \in F} |\cos(\pi(Vh(i)/p+W/3))|.
\]

If $V = 0$ then $W \neq 0$, and so $|\cos(\pi(Vh(i)/p+W/3))| \le \tau$ for some $\tau < 1$. Therefore the corresponding summand in the formula above is $e^{-\Omega(|F|)} = e^{-\Omega(p)}$.

The more interesting case is when $V \neq 0$. Since $p$ is prime, if we plot the values of $Vv/p+W/3 \bmod 1$ for $v \in \{0,\dots,p-1\}$, then we get $p$ equally spaced values. In particular, only $(c/2)p+1$ of them are within distance $c/4$ of $0$ or $1$. Any other value satisfies $|\cos \pi(Vv/p+W/3)| \le \sigma_c$ for some $\sigma_c < 1$ depending on $c$. The corresponding summand in the formula above thus has at least $(c/2)p-2 = \Omega(p)$ factors which are at most $\sigma_c$, and so it is $e^{-\Omega(p)}$.

Since each of the $3p-1$ summands is $e^{-\Omega(p)}$, the entire sum is $e^{-\Omega(p)}$.
\end{proof}

\medskip

\Cref{lem:anticoncentration} is reminiscent of a classical inequality in Littlewood--Offord theory due to S\'ark\"ozy and Szemer\'edi~\cite{sarkozy-szemeredi}, which states that if $b_1,\dots,b_r$ are independent fair random bits and $h_1,\dots,h_r$ are distinct integers then $\Pr[\sum_i h_i b_i = n] = O(r^{-3/2})$ for every $n$. We obtain a similar bound modulo~$q=3p$ using an analog of the Hal\'asz inequality~\cite{halasz} due to Chen~\cite{chen2026reciprocal}, which we now state.

\begin{theorem}[{\cite[Lemma 9.6]{chen2026reciprocal}}] \label{thm:chen}
For $q \ge 2$, let $h_1,\dots,h_r \in \mathbb{Z}_q^\times$ be invertible, and let $\mathbf{h} = \sum_i h_i b_i$, where $b_1,\dots,b_r$ are independent uniformly random bits.

There exists $\delta>0$ such that for every integer $1 \le k \le \delta r$ we have
\[
 \max_{v \in \mathbb{Z}_q}[\Pr[\mathbf{h} = v]] \le \frac{1}{q} + O\left(\frac{\sqrt{k} R_k}{r^{2k+1/2}} + e^{-\Omega(r)}\right),
\]
where $R_k$ is the number of tuples $(i_1,\dots,i_{2k})$ such that $h_{i_1} + \cdots + h_{i_k} = h_{i_{k+1}} + \cdots + h_{i_{2k}}$ (in $\mathbb{Z}_q$). 
\end{theorem}

We will only need the case $k = 1$.

\begin{corollary} \label{cor:chen}
For $q \ge 2$, let $h_1,\dots,h_r \in \mathbb{Z}_q^\times$ be invertible, and let $\mathbf{h} = \sum_i h_i b_i$, where $b_1,\dots,b_r$ are independent uniformly random bits.

There exists $R>0$ such that if $r \ge R$ and all $h_i$ are distinct then
\[
 \max_{v \in \mathbb{Z}_q}[\Pr[\mathbf{h} = v]] \le \frac{1}{q} + O\left(\frac{1}{r^{3/2}}\right).
\]

Without assuming distinctness (but still assuming $r \ge R$), we have
\[
 \max_{v \in \mathbb{Z}_q}[\Pr[\mathbf{h} = v]] \le \frac{1}{q} + O\left(\frac{1}{r^{1/2}}\right).
\]
\end{corollary}

\begin{proof}[Proof of \Cref{lem:anticoncentration}]
We start with the first bound.
Let $F$ be the set of free coordinates of $\Lambda$, and let $F' \subseteq F$ be a subset of the free coordinates of size $r$ representing all hash values. It suffices to prove the upper bound after fixing the value of all coordinates outside $F'$. We can then view $(w_3(\mathbf{x}),h(\mathbf{x}))$ (up to translation) as a random sum $\sum_{i \in F'} (1,h(i)) \mathbf{x}_i$. Identifying $\mathbb{Z}_3 \times \mathbb{Z}_p$ with $\mathbb{Z}_{3p}$ via the Chinese remainder theorem, the images of $(1,h(i))$ are invertible (since $h(i) \ne 0$), and so the lemma follows immediately from the first bound in \Cref{cor:chen}.

The second bound follows from a similar argument, using all free coordinates of $\Lambda$ and the second bound in \Cref{cor:chen}.
\end{proof}

\subsection{Counting unmatched vertices}

We are now ready to start the proof of \Cref{thm:one-label}. A vertex in $\{0,1\}^n$ is \emph{unmatched} if it belongs to one of the graphs $G_r$, but wasn't part of the random maximum matching used to construct $C_1$. We denote the set of unmatched vertices by $U$.

Our goal in this section is to bound the (deterministic) size of $U$.

\begin{lemma} \label{lem:U}
The number of unmatched vertices satisfies
\[
 |U| = O\left(\sqrt{\frac{p}{n}} + \frac{p}{2^{n/p}} + \frac{1}{p}\right) 2^n.
\]
\end{lemma}

The proof will require decomposing $G_r$ into its connected components. Since this decomposition will also be needed when analyzing the merging process, we describe it outside of the proof of \Cref{lem:U}.

Consider a specific graph $G_r$, with parts $L_{3r+1},L_{3r+2}$ corresponding to vertices at levels $3r+1,3r+2$, respectively. Color its edges $(x,x+e_i)$ by $h(i)$. Edges $(x,y)$ of color $v$ satisfy $h(x) = v$ and $h(y) = 2v$, and this already decomposes $G_r$ into subgraphs $G_{r,v}$ for all $v \ne 0$. The endpoints of all such edges moreover agree on the value of coordinates whose hash value is not $v$. Denoting the common value on these coordinates by $x_{\ne v}$, this gives a further decomposition into subgraphs $G_{r,v,x_{\ne v}}$.

A vertex $x$ at level $3r+1$ belongs to $G_{r,v,x_{\ne v}}$ if $h(x) = v$ and its Hamming weight satisfies $|x| = 3r+1$. Let $o$ denote the number of $1$s in coordinates whose hash value is $v$. Then $v = h(x) = h(x_{\ne v}) + vo$ and $3r+1 = |x| = |x_{\ne v}| + o$. Therefore, if $G_{r,v,x_{\ne v}}$ is nonempty, then a vertex $x$ at level $3r+1$ belongs to $G_{r,v,x_{\ne v}}$ if $x$ agrees with $x_{\ne v}$ and has $o$ many $1$s in the coordinates $h^{-1}(v)$, for some fixed $o = o(G_{r,v,x_{\ne v}})$. Similarly, a vertex $y$ at level $3r+2$ belongs to $G_{r,v,x_{\ne v}}$ if $y$ agrees with $x_{\ne v}$ and has $o+1$ many $1$s in $h^{-1}(v)$.

This description shows that:
\begin{itemize}
\item The two parts of $G_{r,v,x_{\ne v}}$ have sizes $\binom{|h^{-1}(v)|}{o}$ and $\binom{|h^{-1}(v)|}{o+1}$, for some $o$.
\item The graph $G_{r,v,x_{\ne v}}$ is bi-regular: every vertex at level $3r+1$ has degree $|h^{-1}(v)|-o$, and every vertex at level $3r+2$ has degree $o+1$.

This implies that every maximum matching saturates the smaller part. Furthermore, each edge belongs to a random maximum matching with probability
\[
 \frac{1}{\max(|h^{-1}(v)|-o,o+1)} \ge
 \frac{2}{|h^{-1}(v)|+1} = \Omega\left(\frac{p}{n}\right).
\]
\end{itemize}

We can now prove \Cref{lem:U}.

\begin{proof}
Any vertex belonging to one of the $G_r$ whose hash value is zero is isolated, and so unmatched. \Cref{lem:equidistribution} shows that there are $O(2^n/p)$ of these.

If a vertex $x$ belonging to one of the $G_r$ whose hash value is $v \ne 0$ then either it belongs to one of the $G_{r,v,x_{\ne v}}$, or it is \emph{exceptional}: it is at level $3r+1$ and $x_i = 1$ for all $i \in h^{-1}(v)$, or it is at level $3r+2$ and $x_i = 0$ for all $i \in h^{-1}(v/2)$. For each $v$, we can bound the number of exceptional vertices by $2 \cdot 2^{n-|h^{-1}(v)|}$, for a total of $O(p 2^{(1-1/p)n})$.

The number of unexceptional unmatched vertices whose hash value is nonzero is
\[
 U_{\neq 0} := \sum_{r,v,x_{\ne v}} \left|\binom{|h^{-1}(v)|}{o(G_{r,v,x_{\ne v}})} - \binom{|h^{-1}(v)|}{o(G_{r,v,x_{\ne v}}) + 1}\right|,
\]
where the sum goes over all $r,v,x_{\ne v}$ such that $G_{r,v,x_{\ne v}}$ is nonempty (recall that this subgraph is defined only when $v \ne 0$).

Fix $v \ne 0$. A choice of $x_{\ne v}$ is such that $G_{r,v,x_{\ne v}}$ is nonempty and $o(G_{r,v,x_{\ne v}}) = o$ if $h(x_{\ne v}) = (1-o)v$ and $|x_{\ne v}| \equiv 1-o \pmod 3$. \Cref{lem:equidistribution} shows that the number of $x_{\ne v}$ satisfying this for some $r$ is
\[
 \left(\frac{1}{3p} \pm e^{-\Omega(p)}\right) 2^{n-|h^{-1}(v)|}.
\]
It follows that
\[
 U_{\neq 0} \le \sum_{v \in \mathbb{Z}_p \setminus \{0\}} \left(\frac{1}{3p} + e^{-\Omega(p)}\right) 2^{n-|h^{-1}(v)|} \sum_{o=0}^{|h^{-1}(v)|-1|} \left|\binom{|h^{-1}(v)|}{o} - \binom{|h^{-1}(v)|}{o + 1}\right|.
\]

We can bound the inner sum as follows. Partition it into two parts: $o+1 \le |h^{-1}(v)|/2$, and $o+1 > |h^{-1}(v)|/2$. The first part is
\[
 \sum_{o+1 \le |h^{-1}(v)|/2} \left(\binom{|h^{-1}(v)|}{o+1} - \binom{|h^{-1}(v)|}{o}\right) = \binom{|h^{-1}(v)|}{\lfloor |h^{-1}(v)|/2\rfloor} - 1.
\]
The second part has the same sum. Therefore
\begin{align*}
 U_{\neq 0} &\le \sum_{v \in \mathbb{Z}_p \setminus \{0\}} \left(\frac{1}{3p} + e^{-\Omega(p)}\right) 2^{n-|h^{-1}(v)|} \cdot 2\binom{|h^{-1}(v)|}{\lfloor |h^{-1}(v)|/2\rfloor} \\ &\le \sum_{v \in \mathbb{Z}_p \setminus \{0\}} \left(\frac{1}{3p} + e^{-\Omega(p)}\right) \frac{2^n}{\Theta(\sqrt{|h^{-1}(v)|})} = O\left(\sqrt{\frac{p}{n}}\right) 2^n.
\end{align*}

Summing all three types of unmatched vertices (those whose hash value is zero; those whose hash value is nonzero and are exceptional; those whose hash value is nonzero and are not exceptional), we obtain the bound in the lemma.
\end{proof}

\subsection{Analyzing the merging process}

Recall that $C_2$ is obtained from $C_1$ by repeatedly merging subsets whose union is a subcube. The end result is an irreducible subcube partition $C_2$, each of whose parts is a union of parts of $C_1$. 
We would like to show that $|C_1| - |C_2|$ is small, that is, that the merging process doesn't reduce the number of parts by much.

The first step is showing that with high probability, all subcubes in $C_2$ are such that their free coordinates have relatively few different hash values.
Concretely, define a subcube of $\{0,1\}^n$ (other than $\{0,1\}^n$ itself) to be \emph{$c$-rich} if its free coordinates have at least $cp$ many different hash values.

\begin{lemma} \label{lem:rich}
Fix $c \in (0,1)$ and $k \ge 1$, and suppose that $p = o(n)$ and $p = \omega(\log n)$. With probability $1 - O(k^{-n})$, the partition $C_2$ contains no $c$-rich subcubes.
\end{lemma}
\begin{proof}
Since there are $3^n$ many different subcubes, it suffices to show that the probability that $C_2$ contains a specific $c$-rich subcube $\Lambda$ is $O((3k)^{-n})$.

Let $i$ be a coordinate which is fixed in $\Lambda$. If $x \in \Lambda$ and $C_1$ contains the edge $(x|_{i \gets 0}, x|_{i \gets 1})$, then no union of subcubes in $C_1$ equals $\Lambda$, and so $C_2$ doesn't contain $\Lambda$.

Fix the values of all free coordinates whose hash value is $h(i)$ to $0$, obtaining a subcube $\Lambda' \subseteq \Lambda$ which is $\Omega(c)$-rich (using $cp-1 = \Omega(cp)$). \Cref{lem:equidistribution} shows that a random $\mathbf{x} \in \Lambda'$ is such that $(\mathbf{x}|_{i \gets 0}, \mathbf{x}|_{i \gets 1})$ is an edge with probability $\Omega(1/p)$. Each such edge belongs to $C_1$ with probability $\Omega(p/n)$, and different edges belong to different $G_{r,h(i),x_{\neq h(i)}}$ (since we only vary coordinates whose hash value is different from $h(i)$). Therefore the probability that $C_1$ does not contain any edge of the form $(x|_{i \gets 0}, x|_{i \gets 1})$ for $x \in \Lambda$ is at most
\[
 (1 - \Omega(p/n))^{\Omega(|\Lambda'|/p)} \le 
 (1 - \Omega(p/n))^{\Omega(2^{\Omega(cp)}/p)},
\]
which is $O((3k)^{-n})$ under the stated assumptions on $p$.
\end{proof}

If a subcube is not $c$-rich then we cannot rule out that it appears in $C_2$. However, we can bound the number of such subcubes via the following lemma.

\begin{lemma} \label{lem:poor}
Fix $c \in (0,1)$, and suppose that $p$ is large enough as a function of $c$. If $\Lambda \in C_2 \setminus C_1$ is a subcube which is not $c$-rich such that $\dim \Lambda \ne 3$ then $\Lambda$ contains $\Omega(|\Lambda|)$ vertices unmatched in $C_1$, where the hidden constant depends on $c$, with a single exception: $n \equiv 1 \pmod 3$ and $\Lambda$ connects vertices at levels $n-1$ and $n$.
\end{lemma}
\begin{proof}
Let $V$ be the set of hash values of the free coordinates of $\Lambda$. Every vertex in $\Lambda$ on an eligible level which is matched inside $\Lambda$ must have hash value in $V$ (if at level of the form $3r+1$) or in $2V = \{2v : v \in V\}$ (if at level of the form $3r+2$). \Cref{lem:anticoncentration} bounds the fraction of such vertices by
\[
 \frac{2}{3} \frac{|V|}{p} + O(|V|^{-1/2}) \le \frac{2}{3} c + O(|V|^{-1/2})
\]
if $|V| \ge R$, and by
\[
 \frac{2}{3} \frac{|V|}{p} + O(|V|/\sqrt{\dim \Lambda}) \le \frac{2}{3} c + O(|V|/\sqrt{\dim \Lambda})
\]
if $\dim \Lambda \ge R$.

In contrast, \Cref{lem:equidistribution-w3} shows that the fraction of vertices on levels of the forms $3r+1,3r+2$ is at least $2/3 - O(e^{-\Omega(\dim \Lambda)})$. This shows that the fraction of unmatched vertices is at least
\[
 \frac{2}{3} - \frac{2}{3}c - O(|V|^{-1/2} + e^{-\Omega(\dim \Lambda)})
\]
if $|V| \ge R$, and at least
\[
 \frac{2}{3} - \frac{2}{3}c - O(|V|/\sqrt{\dim\Lambda} + e^{-\Omega(\dim \Lambda)})
\]
if $\dim \Lambda \ge R$.

We can find $\epsilon(c),D(c) > 0$ such that the right-hand side is at least $\epsilon(c)$ as long as $\dim \Lambda \ge D(c)$. Indeed, if $|V|$ is large enough then we use the first bound, and otherwise we use the second bound.
In order to handle the remaining case $\dim \Lambda < D(c)$, we will show that in this case $\Lambda$ contains at least one vertex unmatched in $C_1$, and so a fraction of at least $2^{-\dim \Lambda} > 2^{-D(c)}$.

Suppose first that $\dim \Lambda \ge 4$. If the bottom level of $\Lambda$ is of the form $3r+2$, then its bottom vertex is unmatched in $C_1$, since in $C_1$ it can only be matched to a vertex of lower level. If the bottom level of $\Lambda$ is of the form $3r$, consider the vertices of $\Lambda$ at levels $3r+1$ and $3r+2$. Since $\binom{\dim \Lambda}{1} < \binom{\dim\Lambda}{2}$, at least one of the vertices of $\Lambda$ at these levels must be unmatched. The same holds if the bottom level of $\Lambda$ is of the form $3r+1$, since $\binom{\dim \Lambda}{0} < \binom{\dim \Lambda}{1}$.

If $\dim \Lambda = 0$ and $\Lambda \in C_2$ then $\Lambda \in C_1$. If $\dim \Lambda = 1$ then at least one of the vertices in $\Lambda$ is in a level of the form $3r+1$ or $3r+2$, and so it is unmatched (since $\Lambda \notin C_1$). Finally, if $\dim \Lambda = 2$ then the argument above works, since $\binom{2}{0} < \binom{2}{1} > \binom{2}{2}$.
\end{proof}

The preceding lemma leaves out subcubes of dimension $3$. Fortunately, these are easy to handle.

\begin{lemma} \label{lem:cube}
If $\Lambda \in C_2$ has dimension $3$ then either $\Lambda$ contains a vertex unmatched in $C_1$, or its bottom vertex $x$ satisfies $h(x) = w_3(x) = 0$.
\end{lemma}
\begin{proof}
Since $\dim \Lambda = 3$, $\Lambda$ contains two consecutive levels of the form $3r+1,3r+2$. If the number of vertices in these levels is not the same then $\Lambda$ must contain a vertex unmatched in $C_1$. Otherwise, the bottom vertex must be at level $3r$. If any of the vertices in levels $3r+1,3r+2$ is unmatched, we are done. Otherwise, $\Lambda$ must have the form
\[
 \{x\},\{x+e_i,x+e_i+e_j\},\{x+e_j,x+e_j+e_k\},\{x+e_k,x+e_k+e_i\},\{x+e_i+e_j+e_k\},
\]
where $i,j,k$ are the free coordinates of $\Lambda$, and $e_i$ is the basis vector in direction $i$.

By definition of $G_r$, we must have $h(j) = h(x+e_i) = h(x) + h(i)$, and so $h(x) = h(j) - h(i)$. Similarly $h(x) = h(k) - h(j)$ and $h(x) = h(i) - h(k)$, and so $3h(x) = 0$, implying $h(x) = 0$.
\end{proof}

We can now complete the proof of \Cref{thm:one-label}.
\begin{proof}
Let $p$ be such that $p = \omega(\log n)$ and $p = o(n)$, and let $c = 1/2$ (any constant in $(0,1)$ would work). 

We start by bounding the size of $C_1$. The partition $C_1$ consists of points and edges. All points at levels $3r$ are contained in $C_1$, and so by \Cref{lem:equidistribution-w3}, $C_1$ contains at least $(1/3 - e^{-\Omega(n)}) 2^n$ points. Therefore
\[
 |C_1| \ge \left(\frac{2}{3} - e^{-\Omega(n)}\right) 2^n.
\]

It remains to bound $|C_1| - |C_2|$. This is the number of parts lost in the merging process. If $\Lambda \in C_2 \setminus C_1$ then $\Lambda$ results from merging at most $|\Lambda|$ parts, and so
\[
 |C_1| - |C_2| \le \sum_{\Lambda \in C_2 \setminus C_1} |\Lambda|.
\]

We bound the expected value of this sum by considering different types of subcubes $\Lambda$:
\begin{itemize}
\item Subcubes which are $c$-rich: The total contribution of such subcubes can be at most $2^n$. Choosing $k = 4$ in \Cref{lem:rich}, the expected contribution is $O(2^{-n})$.
\item Subcubes which are not $c$-rich, and whose bottom vertex $x$ doesn't satisfy $h(x) = w_3(x) = 0$: \Cref{lem:poor,lem:cube} show that the total contribution of such subcubes is $O(|U|)$, which we can bound using \Cref{lem:U}.
\item Subcubes whose bottom vertex $x$ satisfies $h(x) = w_3(x) = 0$: each such subcube has a different bottom vertex, and so \Cref{lem:equidistribution} shows that there are at most $O(2^n/p)$ such subcubes.
\end{itemize}

In total, we get that
\[
 \mathbb{E}[|C_1| - |C_2|] \le O(2^{-n)} + O(|U|) + O\left(\frac{2^n}{p}\right) \le O\left(\sqrt{\frac{p}{n}} + \frac{p}{2^{n/p}} + \frac{1}{p} \right) 2^n.
\]
Choosing $p = \Theta(n^{1/3})$ (which is possible by Bertrand's postulate), this is $O(2^n/n^{1/3})$, completing the proof together with the bound on $|C_1|$.
\end{proof}

\section{AI usage}
\label{sec:AI}

\paragraph{Minimum size}
ChatGPT~6 proved \Cref{thm:minimum-size} using a different and longer proof. The idea is to lower-bound the dimension of the space of functions $\{0,1\}^n \to \mathbb{R}$ which are constant on each part of $\scp$.
Take a generic product measure $\mu$, chosen by taking a uniform bias in $[0,1]$ for each coordinate independently. Given a function $f\colon \{0,1\}^n \to \mathbb{R}$, the corresponding function $\hat{f} \colon \scp \to \mathbb{R}$ is obtained by averaging over each part with respect to $\mu$. Tightness implies that the functions $1,\widehat{x_1},\dots,\widehat{x_n}$ are linearly independent, and so in order to prove \Cref{thm:minimum-size}, we need to find $n-2$ more linearly independent functions. It turns out that it suffices to consider all quadratic monomials.
Consider the Level~$2$ Fourier characters, average them over the parts, and take the orthogonal projection to $\operatorname{span}(1,\widehat{x_1},\dots,\widehat{x_n})^\perp$. The resulting functions $h_{ij}$ can be realized as the edges of a graph whose vertices are $(i,F)$, where $F$ is a factor in the finest factorization of $A_i$; the edge labeled $h_{ij}$ connects $(i,F)$ and $(j,G)$, where $j \in \dom F$ and $i \in \dom G$. It turns out that distinct $h_{ij},h_{k\ell}$ are nonorthogonal (with respect to $\mu$) iff the corresponding edges share a vertex (this uses the genericity of $\mu$). A simple argument shows that it suffices to find an order of the vertices in which $n-2$ of them have a neighbor preceding them and a neighbor succeeding them. For a given graph, the maximum number of such vertices was determined by Gelbukh~\cite{Gelbukh2022LeafBlocks}, extending classical work of Even and Tarjan~\cite{EvenTarjan1976,LempelEvenCederbaum1967} on the biconnected case; it depends on the block-cut decomposition into cutvertices, bridges, and nontrivial biconnected components. An analysis of the formula of Gelbukh eventually results in the lower bound $n-2$; a key technical component is a version of \Cref{lem:basis}.

ChatGPT~6 also conjectured the characterization of extremal subcube partitions which we mentioned briefly in \Cref{sec:minimum-size}. The characterization was subsequently proved by ChatGPT~6.2. ChatGPT~6.3 simplified the proof of the characterization, and in the process discovered the simplified proof of the lower bound that appears in \Cref{sec:minimum-size}.

The proof in \Cref{sec:minimum-size} uses the linear-algebraic \Cref{lem:rank-increase}. However, it is also possible to deduce \Cref{thm:minimum-size} from the results of \Cref{sec:ordering} completely combinatorially. We prefer the linear-algebraic proof.

\paragraph{Maximum size} ChatGPT~6 refuted the original conjecture of Filmus et al.~\cite{filmus} that $M(n) = \frac{5}{8} \cdot 2^n$. ChatGPT~6.2 showed that $M(n) \sim \frac{2}{3} 2^n$, in several different ways. The original proof used a fixed matching followed by a ``sprinkling'' of random edges, which allows for an easy proof of \Cref{lem:rich}. We asked it to improve the lower order term, which it improved from $O(1/n^{1/3})$ to $O(1/\sqrt{n})$, but the resulting argument is quite complicated, so we decided to omit it. It also gave the barrier result which is briefly mentioned in \Cref{sec:construction}.

The original $O(1/n^{1/3})$ construction prompted two questions: (1) Do we need the sprinkling, or can we just take a random maximum matching? (2) why do we need the hash function $h$? The answer to (1) is the version presented in \Cref{sec:construction}, and the answer to (2) is explained in \Cref{sec:lower-bound}.

All in all, the probabilistic proof of \Cref{sec:maximum-size} was much easier for us to understand compared to the combinatorial / linear-algebraic proof of \Cref{sec:minimum-size}.

\paragraph{Companion manuscript} The companion manuscript~\cite{companion} includes the alternative proof of \Cref{thm:minimum-size}, the characterization of tight irreducible subcube partitions of minimal size, the construction of irreducible subcube partitions of size $(2/3 - O(1/\sqrt{n})) 2^n$, and the corresponding barrier result.

\bibliographystyle{alphaurl}
\bibliography{biblio}

\end{document}